\documentclass[12pt,a4paper]{article}
\usepackage[T1]{fontenc}
\usepackage{lmodern}
\usepackage{amsmath,amssymb,amsthm}
\usepackage[a4paper,margin=27mm,footskip=14mm]{geometry}
\usepackage{microtype,enumitem}
\usepackage{titlesec,xcolor,needspace}
\definecolor{crossref}{RGB}{0,116,146}
\usepackage[colorlinks=true,linkcolor=crossref,citecolor=crossref,
 urlcolor=black,pdftitle={A linear bound for cyclability in k-connected k-regular graphs},
 pdfauthor={Xia Li and Weihua Yang}]{hyperref}
\renewcommand{\le}{\leqslant}
\renewcommand{\ge}{\geqslant}
\newcommand{\fl}[1]{\left\lfloor #1\right\rfloor}
\newcommand{\Cp}{\mathit{Cp}}
\newcommand{\calC}{\mathcal C}
\newcommand{\calD}{\mathcal D}
\newcommand{\calP}{\mathcal P}
\newcommand{\calU}{\mathcal U}
\newcommand{\eps}{\varepsilon}
\newcommand{\bd}{\partial}
\newcommand{\sm}{\setminus}

\newcommand{\proofpart}[1]{\par\addvspace{10pt}\noindent\textbf{#1.}\enspace}
\newcommand{\paperref}[2]{\hyperref[#2]{#1~\ref*{#2}}}
\newcommand{\K}{\mathcal K}
\newcommand{\LL}{\mathcal L}
\newcommand{\BB}{\mathcal B}
\newtheoremstyle{paper}{11pt plus 2pt minus 2pt}{11pt plus 2pt minus 2pt}%
 {\itshape}{}{\bfseries}{.}{.5em}{\thmname{#1}\thmnumber{ #2}\thmnote{ \normalfont(#3)}}
\theoremstyle{paper}
\newtheorem{known}{Theorem}

\newtheorem{theorem}{Theorem}[section]
\newtheorem{lemma}[theorem]{Lemma}
\newtheorem{proposition}[theorem]{Proposition}
\newtheorem{corollary}[theorem]{Corollary}
\newtheorem{question}[theorem]{Question}
\numberwithin{equation}{section}
\setlist[enumerate]{label=\textit{(\roman*)},leftmargin=2.3em,topsep=5pt,itemsep=3pt,parsep=0pt}

\titleformat{\section}{\normalfont\large\bfseries}{\thesection.}{.5em}{}
\titleformat{\subsection}{\normalfont\normalsize\bfseries}{\thesubsection.}{.5em}{}
\titlespacing*{\section}{0pt}{16pt plus 3pt minus 2pt}{11pt plus 1pt minus 2pt}
\titlespacing*{\subsection}{0pt}{13pt plus 2pt minus 1pt}{10pt plus 1pt minus 2pt}
\renewenvironment{proof}[1][\proofname]{%
 \par\addvspace{11pt plus 2pt minus 2pt}\normalfont\noindent
 \textbf{#1.}\enspace\ignorespaces}{%
 \unskip\nobreak\hspace{.9em}\hbox{$\square$}\par
 \addvspace{11pt plus 2pt minus 2pt}}

\allowdisplaybreaks[1]
\title{\bfseries\LARGE A linear bound for cyclability in\\[3pt]
       $k$-connected $k$-regular graphs}
\author{\Large\textbf{Xia Li}$^{a}$ \qquad\qquad
        \Large\textbf{Weihua Yang}$^{b*}$\\[9pt]
 \small $^{a}$\,Taiyuan Normal University, China\quad
 \href{mailto:lxycy614@163.com}{\texttt{lxycy614@163.com}}\\[3pt]
 \small $^{b}$\,Taiyuan University of Technology, China\quad
 \href{mailto:yangweihua@tyut.edu.cn}{\texttt{yangweihua@tyut.edu.cn}}}
\date{}
\begin{document}
\maketitle
\thispagestyle{plain}
\begingroup
\renewcommand{\thefootnote}{\fnsymbol{footnote}}
\footnotetext[1]{Corresponding author.}
\endgroup
\begin{abstract}
\small
In 1960, Dirac proved that every $k$-connected graph is
$k$-cyclable for $k\ge 2$. This is best possible in general.
For $k\ge 3$, let $h(k)$ be the largest integer $s$ such that
every $k$-connected $k$-regular graph is $(k+s)$-cyclable.
In 2002, H\"aggkvist and Mader proved that
$h(k)\ge \lfloor\sqrt{k}/3\rfloor$ and conjectured that
$h(k)=\Theta(k)$. We prove that
$h(k)\ge \lfloor k/100\rfloor$, thereby settling their conjecture.


\end{abstract}

\section{Introduction}\label{intro}

A set $A\subseteq V(G)$ is \emph{cyclable} in $G$ if some circuit of
$G$ contains every vertex of $A$. We say that $G$ is \emph{$r$-cyclable},
or has property $\calC(r)$, if every set of at most $r$ vertices of $G$
is cyclable.

In 1960, Dirac~\cite{Dirac} proved that every $k$-connected
graph is $k$-cyclable for $k\ge2$. Even if every vertex has
degree $k$ or $k+1$, one cannot in general prescribe $k+1$ vertices
on a common circuit.

How much can Dirac's bound be improved if the graph is $k$-regular?
For $k\ge3$, let $h(k)$ denote, as in H\"aggkvist and Mader~\cite{HM},
the largest integer $s$ such that every $k$-connected $k$-regular graph
has property $\calC(k+s)$.
By the nine-point theorem of Holton et al.~\cite{Nine},
every $3$-connected cubic graph is $9$-cyclable.
The Petersen graph shows that this bound is sharp.
Hence $h(3)=6$.
Holton~\cite{Holton} proved that $h(k)\ge4$ for all $k\ge3$.
In 2002 H\"aggkvist and Mader~\cite{HM} obtained the following
bound by a variant of the hopping lemma.

\begin{known}[H\"aggkvist and Mader {\cite{HM}}]\label{HM}
Every $k$-connected $k$-regular graph, $k\ge2$, is
$(k+\lfloor\sqrt{k}/3\rfloor)$-cyclable.
\end{known}

The non-Hamiltonian graphs constructed by Meredith~\cite{Meredith}
give $h(k)\le9k-11$ (see~\cite{HM}). For even $k$,
McCuaig and Rosenfeld~\cite{MR} obtained the sharper bounds
\[
 h(k)\le
 \begin{cases}
  5k-4 & \text{if } k\equiv0\pmod4,\\
  7k-5 & \text{if } k\equiv2\pmod4.
 \end{cases}
\]
H\"aggkvist and Mader~\cite{HM} conjectured that $h(k)$ is
of order $k$. We prove their conjecture.

\begin{theorem}\label{main}
Let $G$ be a $k$-connected $k$-regular graph, $k\ge2$. Every set of
at most $k+\lfloor k/100\rfloor$ vertices of $G$ lies on a common circuit.
\end{theorem}

In particular, for $k\ge3$,
\[
 \max\{4,\lfloor\sqrt{k}/3\rfloor,\lfloor k/100\rfloor\}
 \le h(k)\le9k-11.
\]
A theorem of Flandrin,
Gy\H{o}ri, Li and Shu~\cite[Corollary~5]{FGLS} gives $2k$-cyclability
for every $k$-connected graph without an induced $K_{1,4}$, $k\ge3$.
For $k\ge4$ this hypothesis fails even for $K_{k,k}$, and indeed
for every triangle-free $k$-regular graph.

Let $S$ be a vertex cut of a $k$-connected $k$-regular graph $G$.
Each component $D$ of $G-S$ has at least $k$ neighbours in $S$.
Denote by $e(D,S)$ the number of edges joining $D$ to $S$.
Summing the degrees of the vertices in $S$, we obtain
\begin{equation}\label{budget}
 \omega(G-S)\le\sum_D\fl{\frac{e(D,S)}{k}}
 \le\frac1k\sum_D e(D,S)=|S|-\frac{2|E(G[S])|}{k},
\end{equation}
where \(\omega(G-S)\) denotes the number of components of \(G-S\). Equality \(\omega(G-S)=|S|\) is attained, for instance, by \(K_{k,k}\). In the equality case, if each component contains a prescribed vertex, then any circuit through the prescribed vertices must meet every vertex of \(S\) and intersect each component in a single path, possibly trivial. This follows since deleting \(S\) from a circuit leaves at most \(|S|\) paths. Thus the problem of finding a circuit through prescribed vertices is closely related to that of covering prescribed vertices in the components of \(G-S\) by disjoint paths.

Let $A^*$ be a noncyclable set of $k+z$ vertices, where
$12\le z\le k/100$, such that every proper subset of $A^*$
is cyclable. In \paperref{Section}{cut-sec}, we show that
there exists a cut $S$ with
\[
 |S|\le k+3.45z
 \quad\text{and}\quad
 \omega_{A^*}(G-S)\ge |S|-4.33z,
\]
where $\omega_{A^*}(G-S)$ denotes the number of components
of $G-S$ meeting $A^*$. Following H\"aggkvist and
Mader~\cite{HM}, we first choose a circuit through all
but one vertex of $A^*$. By contracting certain disjoint
subgraphs associated with this circuit, we obtain an
auxiliary graph to which Gallai's theorem can be applied.

In \paperref{Section}{local-sec}, we show that, under
the hypotheses of \paperref{Lemma}{local}, the prescribed
vertices in a component $D$ of $G-S$ can be covered by
at most $\lfloor e(D,S)/k\rfloor$ disjoint paths, each
with both ends in $S$ and all internal vertices in $D$.
In \paperref{Section}{finish}, we apply this lemma after
a suitable reduction of $S$ and use the components
containing exactly one vertex of $A^*$ to join the
paths into a circuit through $A^*$.

\Needspace{8\baselineskip}
\subsection*{Notation and preliminaries}
We only consider finite, simple, undirected graphs. A circuit is defined as a simple cycle. We follow~\cite{HM} and write $|G|$, $d(x,G)$ and
$\Cp(x;G)$ for the order of $G$, the degree of $x$ and the component
of $G$ containing $x$, respectively. We often identify a subgraph
with its vertex set. For $U\subseteq V(G)$ let $N(U,G)$ be the set
of vertices outside $U$ with a neighbour in $U$. For disjoint $U,W$
let $e(U,W)$ count the edges between them. Write $\K(H)$ for the
set of components of $H$, $\omega(H)=|\K(H)|$, and $\omega_A(H)$
for the number of members of $\K(H)$ meeting $A$. A \emph{cut} of
$G$ is a set $S$ with $\omega(G-S)\ge2$.

On an oriented path or circuit $C$ we denote the section from $x$ to
$y$ by $C[x,y]$. Round brackets indicate omitted ends. A
\emph{$T$-segment} is a section $C[x,y]$ with distinct ends in $T$
and $C(x,y)\cap T=\varnothing$. We call $C(x,y)$ the corresponding
open segment.

Disjoint paths are vertex-disjoint. A $(U,W)$-path has one end in
$U$, the other in $W$ and no internal vertex in $U\cup W$. For
$x\notin T$, an $(x,T)$-fan of order $r$ consists of $r$ such paths
from $x$ to $T$, disjoint except at $x$. In a $k$-connected graph
there is such a fan of order $\min\{k,|T|\}$, by Menger's theorem.

A \emph{proper $R$-path} has distinct ends in $R$ and no internal
vertex in $R$. Let $\nu(H,R)$ be the maximum number of disjoint
proper $R$-paths in $H$.

\begin{known}[Gallai {\cite{Gallai,Schrijver}}]\label{gallai}
For $R\subseteq V(H)$,
\[
 \nu(H,R)=\min_{Z\subseteq V(H)}
 \left\{|Z|+\sum_{J\in\K(H-Z)}\fl{\frac{|J\cap R|}{2}}\right\}.
\]
\end{known}

A graph of order at least $2j$ is \emph{$j$-linked} if any $j$
disjoint pairs of vertices can be joined by $j$ disjoint paths,
one for each pair.

\begin{known}[Thomas and Wollan {\cite[Corollary~1.2]{TW}}]\label{tw}
Every $2j$-connected graph $H$ with $|E(H)|\ge5j|H|$ is $j$-linked.
\end{known}

We shall use the following consequence of Hall's theorem.

\begin{known}\label{hall}
Let $G$ be a bipartite graph with bipartition $(X,Y)$,
where $|X|=|Y|=n\ge 1$. If
\[
 \min_{x\in X}d(x,G)+\min_{y\in Y}d(y,G)\ge n,
\]
then $G$ has a perfect matching.
\end{known}

\begin{proof}
Otherwise, by Hall's theorem, there exists a nonempty set
$U\subseteq X$ with $|N(U,G)|<|U|$. For any $x\in U$
and $y\in Y\setminus N(U,G)$, we have
\[
 d(x,G)+d(y,G)
 \le |N(U,G)|+n-|U|<n,
\]
a contradiction.
\end{proof}

\section{A cut separating the prescribed vertices}\label{cut-sec}

The following proposition does not require regularity.

\begin{proposition}\label{cut}
Let $G$ be $k$-connected and let $z$ be an integer with $12\le z\le k/100$.
Suppose that $A^*$ is a noncyclable set, minimal under inclusion, with
$k<|A^*|\le k+z$. Then $G$ has a cut $S$ such that
\[
 |S|\le k+3.45z\qquad\text{and}\qquad
 |S|-\omega_{A^*}(G-S)\le4.33z.
\]
\end{proposition}

\begin{proof}
Choose $a_0\in A^*$ and put $A=A^*\sm\{a_0\}$. By minimality there
is a circuit through $A$. Of all such circuits choose $C$ for which
the component $M_0=\Cp(a_0;G-V(C))$ has least order. Put
$X_1=N(M_0,G)$ and fix an orientation of $C$.

There is no path in $G-M_0$ with distinct ends in $X_1$ containing
$A\cup X_1$. Otherwise, joining its ends through $M_0$ gives
a circuit through $A$. If this circuit missed $a_0$, the component
left at $a_0$ would be a proper subgraph of $M_0$, since the circuit
contains $X_1$ and meets $M_0$. In particular, every open
$X_1$-segment of $C$ meets $A$, as otherwise the complementary
section would be such a path. Thus $C-X_1$ is nonempty and $k\le |X_1|\le |A|$.

We use the construction of H\"aggkvist and Mader~\cite[pp.~147--150]{HM}.
Let $Y_1$ consist of the vertices of $A$ which occur alone in an open
$X_1$-segment. Counting the vertices of $A$ in these open segments gives
\[
  |A|\ge |Y_1|+2(|X_1|-|Y_1|),\qquad |Y_1|\ge k-z+1.
\]
For $y\in Y_1$ write $L=x_l(y)$ and $R=x_r(y)$ for the preceding and
succeeding vertices of $X_1$ on $C$. In
\[
 \widetilde C_y=G\big[\Cp(y;G-V(C[R,L]))\cup\{L,R\}\big]
\]
consider the pairs separating $y$ from $\{L,R\}$, allowing $L$ and
$R$ themselves. Each pair has a vertex on each of $C[L,y)$ and
$C(y,R]$. Let $E_y=\{s_l(y),s_r(y)\}$ be the pair closest to $y$ on
these two sections, respectively (see~\cite[p.~148]{HM}). Put
\[
 C_y=\Cp(y;\widetilde C_y-E_y),\quad X_2(C_y)=N(C_y,G)\sm E_y,
 \quad X=X_1\cup\bigcup_{y\in Y_1}X_2(C_y).
\]
Thus $X\subseteq V(C)$, $C_y\cap M_0=\varnothing$ and
$C_y\cap A^*=\{y\}$. We record the properties we shall use.
\begin{enumerate}
\item The $C_y$ are disjoint. Each misses $X$ and every $E_{y'}$.
\item For $s\in E_y$ and $x\in X_2(C_y)$ there is an $(s,x)$-path
through $y$ with interior in $C_y$. There is a $(y,X_2(C_y))$-fan
$\gamma_y$ of order $k-2$ with all its internal vertices in $C_y$.
\item If an $A$-segment $I$ contains at least two vertices of $X$,
then $I$ misses $X_1$ and there is a $y\in Y_1$ such that
\[
  \{y'\in Y_1:x\in X_2(C_{y'})\}=\{y\}\qquad(x\in I\cap X).
\]
\end{enumerate}
Indeed, by~\cite[(3)]{HM} every open $X$-segment with an end in
$X_1$ meets $A$. Were there a vertex of $X$ in $C(L,R)$, the first
and last open $X$-segments of $C[L,R]$ would account for two vertices
of $A$. This proves (i) together with~\cite[(4)]{HM}. The path in
(ii) is given by~\cite[(2)]{HM}. For the fan, observe that
$N(C_y,G)$ separates $C_y$ from $M_0$. Take a fan of order $k$ from
$y$ to this neighbourhood and retain $k-2$ arms avoiding $E_y$.
For (iii) see~\mbox{\cite[(6)]{HM}}.

For each segment in (iii) delete the corresponding $y$ from $Y_1$,
counting a deletion only once. Let $Y$ be the remaining set and put
\[
 B=X_1\cup\bigcup_{y\in Y} X_2(C_y),\qquad b=|Y|,\qquad \beta=|B|-k.
\]
Each $A$-segment contains at most one vertex of $B$, and those in
(iii) contain none. At least $|B|$ segments meet $B$, so we deleted
at most $|A|-|B|\le z-1-\beta$ vertices. Hence
\begin{equation}\label{centres}
 0\le\beta\le z-1,\qquad b\ge k-2z+2+\beta,\qquad
 N(C_y,G)\sm B\subseteq E_y\quad(y\in Y).
\end{equation}

For $y\in Y$ let $X'_2(y)$ be the set of ends of $\gamma_y$.
Form the bipartite graph $J$ on $Y,B$ by joining each $y$ to
the vertices of $X'_2(y)$. Set
\[
 B_0=\{x\in B:d(x,J)\ge0.14b\},\quad h=|B_0|,\quad
 Q=A^*\sm(Y\cup B_0),\quad q=|Q|.
\]
We have $q\le3z$ by~\eqref{centres}. Each $y$ misses precisely
$\beta+2$ vertices of $B$ in $J$. Counting nonedges at $B\sm B_0$
gives $0.86|B\sm B_0|\le\beta+2$ and hence
\[
 k-h\le\frac{0.14\beta+2}{0.86}
 \le\frac{0.14z+1.86}{0.86}\le0.35z.
\]
Since $b+q\le k+z$, we may put
\begin{equation}\label{threshold}
 t=\max\{0,b+q-h\}\le1.35z.
\end{equation}

In $G-B$ contract each $C_y$, $y\in Y$, to a vertex $v_y$.
Let $H$ be the resulting simple graph and $R=\{v_y:y\in Y\}$.

\proofpart{Claim} \emph{We have $\nu(H,R)<t$.}

Suppose that $H$ contains $t$ disjoint proper $R$-paths. For $t=0$
start with the empty family. By (i) and~\eqref{centres}, $R$ is
independent and the neighbour of any end $v_y$ on its path is in
$E_y\sm B$. By (ii) we can extend the uncontracted part of the path
from this neighbour
through $y$ to any vertex of $X'_2(y)\cap B_0$, using only $C_y$
internally. There are at least $h-\beta-2>2t$ choices at each end.
Taking distinct ends gives a family $\calP$ of $t$ disjoint proper
$B_0$-paths in $G$. They contain $2t$ vertices of $Y$ and miss all
other $C_y$, $y\in Y$.

We modify $\calP$ until it covers $Q$. Write $V(\calP)$ for the union
of the vertex sets of its paths. Let $s=|\calP|$, $w=|Y\cap V(\calP)|$
and let $c$ be the number of internal vertices in $B_0$. Mark all
vertices of $(A^*\cup B_0)\cap V(\calP)$. Call the vertices of
$B_0\sm V(\calP)$ free. For each $y\in Y\sm V(\calP)$ retain the
arms of $\gamma_y$ ending at free vertices or at path ends. These
arms meet the paths only at their ends. We preserve this property
and all marks.

Initially $(s,w,c)=(t,2t,0)$. Each step covers at least one new
vertex of $Q$ and increases $s+c$ by at most one and $w$ by at
most two. Thus after $i$ steps ($i\le q$) we have
\begin{equation}\label{inv}
 s+c\le t+i\le4.35z,\qquad 2t\le w\le2t+2i\le8.7z.
\end{equation}
Assuming these inequalities after $i$ steps, we have at least
$h-\beta-2-2s-c>k-11z$ arms to free vertices in each remaining fan.

Let $a\in Q\sm V(\calP)$. Since $C_y\cap A^*=\{y\}$, the union of
$B_0$, the paths and the retained arms misses $a$. Take a fan of
order $\min\{k,h\}$ from $a$ to this union. For distinct ends $u,v$
of the fan let $P(u,v)$ be the path joining them through $a$ along
the two arms.

If two ends $u,v$ occur strictly between the same two consecutive
marks, substitute $P(u,v)$ for the section between them. Otherwise,
counting first the marks and then the open sections between them,
we find at most
\[
 (w+q+2s+c)+(w+q+s+c)<37z
\]
fan ends on the paths. We may therefore choose $u,v$ off the paths.
An end in $B_0$ is free, even if several retained arms end there.

Suppose first that $u,v$ do not both belong to the same $C_y$,
$y\in Y\sm V(\calP)$. At each nonfree end follow its retained arm
back to the centre, then another arm to a free vertex. If the end
is the centre, use just the latter arm. The two resulting ends can
be chosen distinct. Add the extended path to $\calP$, increasing
$s$ by one and $w$ by at most two.

Otherwise $u,v$ lie on the retained fan at the same $y$. If they
are on one arm, name them in the order $y,\ldots,u,\ldots,v,\ldots,x$,
where $x$ is the end of the arm and possibly $u=y$. If they are on
different arms, let $x$ be the end of the arm through $v$. Use a
further arm to a free vertex $x'\ne x$. The sections from $x'$ to
$y$, from $y$ to $u$, and from $v$ to $x$, together with $P(u,v)$,
form an $(x',x)$-path through $a$ and $y$. If $x$ is free, add the
path. If not, append it to the path ending at $x$ and discard all
arms to $x$ in the remaining fans. Thus $w$ increases by one, as
does just one of $s,c$.

In all cases the interior of $P(u,v)$ avoids the old paths and
retained arms. By (i) the remaining fans still meet $\calP$ only
at path ends. Mark the newly covered vertices of $A^*\cup B_0$.
This proves~\eqref{inv} inductively.

Once $Q$ is covered, $n=b-w\ge k-10.7z$ centres remain. By
\eqref{threshold} and~\eqref{inv},
\[
 n+s+c\le b-2t+t+q\le h.
\]
Of the $h-2s-c$ free vertices take $n-s$ as trivial paths, including
all uncovered vertices of $A^*\cap B_0$. This is possible since
$h-2s-c\ge n-s>3z\ge |A^*\sm Y|$.

At most $(\beta+2)/0.025\le44z$ vertices of $B_0$ have degree less
than $0.975b$ in $J$. Since $n>88z$, arrange the $n$ paths cyclically
so that no two paths with such an end are consecutive. Orient the
paths arbitrarily. Call the last vertex of a path and the first
vertex of the next a \emph{gap}.

In a bipartite graph join each gap to the unused centres adjacent
in $J$ to both its vertices. A centre misses at most $2(\beta+2)$
gaps, since a vertex of $B_0$ occurs in at most two gaps. In each
gap the two degrees in $J$ are at least $0.975b$ and $0.14b$ in
some order. Hence the gap has at least
\[
 (0.975+0.14-1)b-w\ge0.115(k-2z)-8.7z>2(\beta+2)
\]
neighbours. Hall's theorem gives a perfect matching. For each gap
use the two retained arms from its matched centre. Their interiors
are disjoint from one another and from the paths, so we obtain a
circuit through $A^*$, a contradiction. This proves the claim.

Let $p=\nu(H,R)$ and let $Z$ attain the minimum in
\paperref{Theorem}{gallai}. Put $v=|Z|$. The component $M_0$ of $H$ misses
$R$ and hence also $Z$, by minimality. Take
\[
 S=B\cup(Z\sm R)\cup\bigcup_{v_y\in Z\cap R}E_y.
\]
For each $v_y\in Z$ the subgraph $C_y$ is a component of $G-S$.
For $v_y,v_{y'}\notin Z$, a path in $G-S$ from $y$ to $y'$ would
contract to a walk in $H-Z$. Thus a component of $H-Z$ containing
$i>0$ vertices of $R$ reduces the count of distinct components
containing centres by at most $i-1\le2\lfloor i/2\rfloor$. Counting
also $M_0$, which contains $a_0$, gives
\[
 |S|\le k+\beta+2v,\qquad \omega_{A^*}(G-S)\ge b+1-2(p-v).
\]
In particular $S$ is a cut. Since $0\le p<t$,
\[
 p\le b+q-h-1\le z-1+\frac{0.14z+1.86}{0.86}
 =\frac{z+1}{0.86}.
\]
By~\eqref{centres} and $z\ge12$,
\begin{align*}
 |S|-k&\le z-1+2(z+1)/0.86\le3.45z,\\
 |S|-\omega_{A^*}(G-S)&\le k+\beta-b-1+2p\\
 &\le2z-3+2(z+1)/0.86<4.33z.
\end{align*}
These are the required inequalities.
\end{proof}

\section{Paths through a component of \texorpdfstring{$G-S$}{G-S}}\label{local-sec}

We shall cover the prescribed vertices in the components of $G-S$
one component at a time. The set $F$ below allows us to exclude, in
particular, the ends of paths already chosen.

\begin{lemma}\label{local}
Let $S$ be a cut of a $k$-connected $k$-regular graph $G$, and let
$D$ be a component of $G-S$. Put $m=\lfloor e(D,S)/k\rfloor$.
Let $\varnothing\ne P\subseteq V(D)$. Suppose that for some integer~$z$
\begin{equation}\label{scale}
 z\ge12,\qquad k\ge100z,\qquad m\le9.66z,\qquad |P|\le10.66z.
\end{equation}
Suppose there is a set $T\subseteq V(D)$ of size at most $3.45z$ with
\begin{equation}\label{distribution}
 |P\cap C|+|P\cap T|+|T|\le5.33z+1\qquad(C\in\K(D-T)).
\end{equation}
If $F\subseteq S$ and $|F|\le k/3$, then $P$ can be covered by at most
$m$ disjoint paths with ends in $S\sm F$ and interiors in $D$.
\end{lemma}

We prove \paperref{Lemma}{local} in the remainder of this section.
For $U\subseteq V(D)$ write $\bd U=N(U,D)$ and $e(U)=|E(G[U])|$.
As $N(U,G)$ separates $U$ from every other component of $G-S$,
\begin{equation}\label{boundary}
 |N(U,G)\cap S|\ge k-|\bd U|\qquad(\varnothing\ne U\subseteq V(D)).
\end{equation}
In particular $m\ge1$. Throughout, put $\lambda=22z$ and $j=6z$.

\subsection{Disjoint linked subgraphs}

Let $I$ be the union of all nonempty sets $W\subseteq V(D)$ with
$|W|\le16z$ and $|\bd W|<\lambda$. If $x\in I$, take such a $W$
containing $x$. All neighbours of $x$ in $D-I$ belong to $\bd W$, and
$d(x,D)\le |W|-1+|\bd W|<38z$. Hence $x$ has more than $0.62k$
neighbours in $S$. Since $e(D,S)<(m+1)k$ and $m+1<9.75z$,
\begin{equation}\label{small}
 |I|<(m+1)/0.62<16z.
\end{equation}

List the inclusion-minimal nonempty subsets $U$ of $V(D)\sm I$ with
$|\bd U|<\lambda$ in order of nondecreasing size. Recall that $\bd U$
is taken in $D$, so it may meet $I$. Going through the list, select
each set disjoint from all sets previously selected. Denote the
family selected by $\calU$.

\begin{lemma}\label{cross}
For every $W$ on the list there exists $U\in\calU$ with
$|U\sm W|<\lambda$.
\end{lemma}
\begin{proof}
If $W$ was not selected, some $U\in\calU$ meets $W$ and $|U|\le |W|$.
Put $L=U\sm(W\cup\bd W)$ and $R=W\sm(U\cup\bd U)$. We have
\[
 \bd L\subseteq(\bd U\sm W)\cup(U\cap\bd W),\quad
 \bd R\subseteq(\bd W\sm U)\cup(W\cap\bd U).
\]
Thus $|\bd L|+|\bd R|\le|\bd U|+|\bd W|<2\lambda$.
As $L$ and $R$ are proper subsets of $U$ and $W$, respectively,
minimality implies that one is empty. If $L=\varnothing$ then
$U\sm W\subseteq\bd W$, and if $R=\varnothing$ then
$|U\sm W|\le|W\sm U|\le|\bd U|$. For $W\in\calU$ take $U=W$.
\end{proof}

Put $\BB=\calU\cup\{\{x\}:x\in I\}$. A member $U$ of $\BB$ is of
\emph{type I} if $e(U,S)<5k/4$ and of \emph{type II} otherwise.
Let $a$ and $g$ be the respective numbers of such members.
All singletons are of type I. Each member has more than $0.62k$
neighbours in $S$, by~\eqref{boundary} and the estimate for $d(x,D)$
above. Disjointness now gives
\begin{equation}\label{countB}
 a+g=|I|+|\calU|<(m+1)/0.62<16z.
\end{equation}

\begin{lemma}\label{linked}
Each $U\in\calU$ contains a set $K_U$ of more than $10j$ vertices
such that $G[K_U]$ is $2j$-connected and $j$-linked. For $U$ of
type I we may take $K_U=U$.
\end{lemma}
\begin{proof}
Let $n=|U|$. Then $n>16z$ by the definition of $I$.
Since $e(U,S)<9.75zk$ and $e(U,D-U)<22zn$, regularity gives
\begin{equation}\label{density}
 n^2>2e(U)>(n-9.75z)k-22zn\ge78zn-975z^2.
\end{equation}
For $16\le t\le62$ we have $t(78-t)\ge992$. Taking $t=n/z$
therefore gives $n>62z$, whence $2e(U)/n>62z>10j$.

If $U$ is of type I, a cut of order less than $2j$ in $G[U]$
would leave at least two components, each with at least
$k-\lambda-2j$ neighbours in $S$ by~\eqref{boundary}. This gives
$e(U,S)\ge2(k-34z)>5k/4$, a contradiction. Hence $G[U]$ is
$2j$-connected and \paperref{Theorem}{tw} applies.

For $U$ of type II choose $W\subseteq U$ of least order satisfying
\[
 |W|\ge4j,\qquad e(W)>\tfrac{25}{4}j(|W|-2j).
\]
Indeed, $U$ itself qualifies by~\eqref{density}, since
$78zn-975z^2>75z(n-12z)$. As
$r^2/2\le\tfrac{25}{4}j(r-2j)$ for $4j\le r\le10j$, we have
$|W|>10j$. Applying minimality to $W\sm\{v\}$ for each $v\in W$
gives $\delta(G[W])>\tfrac{25}{4}j$.

Suppose $(W_1,W_2)$ is a separation of $G[W]$ of order less than
$2j$ with neither side containing the other. A vertex in
$W_i\sm W_{3-i}$ has all its neighbours in $G[W]$ in $W_i$, so
$|W_i|>4j$ for $i=1,2$. By minimality,
\[
 e(W)\le e(W_1)+e(W_2)
 \le\tfrac{25}{4}j(|W|+|W_1\cap W_2|-4j)
 <\tfrac{25}{4}j(|W|-2j),
\]
a contradiction. Thus $G[W]$ is $2j$-connected. Since
$e(W)>\tfrac{25}{4}j(|W|-2j)>5j|W|$, \paperref{Theorem}{tw} gives the
assertion with $K_U=W$.
\end{proof}

Fix these sets and put $K=\bigcup_{U\in\calU}K_U$. If
$\varnothing\ne W\subseteq V(D)\sm I$ and $|\bd W|<\lambda$, then
$W$ contains a set $W_0$ on our list. By \paperref{Lemma}{cross},
$|U\sm W_0|<\lambda<|K_U|$ for some $U\in\calU$. Hence $W$ meets $K$.
It follows that
\begin{equation}\label{fan}
 \text{each $x\in D-(I\cup K)$ has an $(x,I\cup K)$-fan of order
 $\lambda$ in $D$.}
\end{equation}
Otherwise, by Menger's theorem, some $Z\subseteq V(D)\sm\{x\}$ of
size less than $\lambda$ leaves $W=\Cp(x;D-Z)$ disjoint from
$I\cup K$, although $\bd W\subseteq Z$.

\subsection{Bounding the number of paths}

Add edges to $D$ to make each $K_U$ a clique, and call the resulting
graph $H$. Choose one representative from each member of type I and
let $R$ be the set of the $a$ representatives. Put $p=\nu(H,R)$.
A proper $R$-path allows us to cover two representatives with one
path. We need the following estimate.

\begin{lemma}\label{bound}
$a-p+g\le m$.
\end{lemma}
\begin{proof}
Choose $Z$ as in \paperref{Theorem}{gallai}, put $h=|Z|$ and write
$i_J=|J\cap R|$ for $J\in\K(H-Z)$. Thus
\[
 p=h+\sum_J\lfloor i_J/2\rfloor.
\]
We prove $e(D,S)\ge(a+g-p)k$ by counting edges to $S$ from disjoint
subsets of $D$. If $B$ is of type I and its representative is in $J$,
then
\begin{equation}\label{loss}
 e(B,S)\ge k-h-\lambda-(i_J-1).
\end{equation}
For $B\in\calU$ this follows from~\eqref{boundary}. For $B=\{x\}$,
$x\in I$, fewer than $\lambda$ neighbours of $x$ lie in $D-I$ and
the rest of its neighbours in $D$ lie in $Z$ or $(J\cap R)\sm\{x\}$.

For some members $B$ of type I we shall count only $e(B,S)$.
We mark these members as we proceed and estimate the difference
$(k-h)-e(B,S)$.

First mark the members represented in $Z$. Each contributes at least
$k-38z$ edges. Each is a clique in $H$ and thus meets at most one
component of $H-Z$. In every such component $J$ with $i_J=1$ mark
also the member represented in $J$. By~\eqref{loss} these further
marks give a difference of at most $\lambda$ each. The sum of the differences
so far is at most $(38z+\lambda)h$.

Next, for each $J$ with $i=i_J\ge2$, mark all $i$ members represented
in $J$. By~\eqref{loss} the sum for this $J$ is at most
\[
 i(\lambda+i-1)\le k\lfloor i/2\rfloor.
\]
For $i=2,3$ use $\lambda=22z$ and $k\ge100z$. For $i\ge4$ use
$i\le a<16z$ and $\lfloor i/2\rfloor/i\ge2/5$.

Now take the members $U$ of type II in any order. Mark each still
unmarked member represented in a component meeting $U$. If this
gives $t_U$ new marks, they occur in distinct components $J$, each
with $i_J=1$. Their differences sum to at most $t_U\lambda$, and
we claim that
\[
 e(U,S)\ge k+t_U(\lambda-h).
\]
For $t_U\le1$ this follows from $e(U,S)\ge5k/4$. Otherwise,
$\bd(U\cap J)\subseteq\bd U\cup Z$ for each of the $t_U$ components.
By~\eqref{boundary},
\[
 e(U,S)\ge t_U(k-\lambda-h)\ge k+t_U(\lambda-h),
\]
since $t_U(k-2\lambda)\ge k$.

For each unmarked member count instead the edges from the whole
component $J$ containing its representative. Such components are
distinct and miss all members of type II. They also miss every
marked member of type I. Indeed, if its representative is outside
$Z$, the rest of that clique outside $Z$ lies in the same component
as the representative. Cliques represented in $Z$ were dealt with
at the first marking. Since $\bd J\subseteq Z$, each of the remaining
components contributes at least $k-h$ edges by~\eqref{boundary}.

As $\sum_U t_U\le a$, summation yields
\begin{align*}
 e(D,S)&\ge a(k-h)+gk-(38z+\lambda)h
             -k\sum_J\lfloor i_J/2\rfloor-ah\\
       &=(a+g-p)k+(k-2a-38z-\lambda)h\\
       &\ge(a+g-p)k,
\end{align*}
where the last inequality follows from $2a+38z+\lambda<92z$.
Taking integer parts gives $m\ge a+g-p$.
\end{proof}

\subsection{An edge in each clique}

Let $H^+$ be obtained from $H$ by adjoining $S\sm F$ and the edges
of $G$ between $S\sm F$ and $D$. We first find a family $\calP$ of
at most $m$ disjoint paths in $H^+$, with ends in $S\sm F$ and
interiors in $D$, covering $I$ and using an edge of each $K_U$.
One such edge in each clique will be \emph{reserved} for the
insertion of vertices of $P$.

Take $p$ disjoint proper $R$-paths in $H$ of minimum total length.
Each meets any one $K_U$ in at most two vertices, consecutive if
there are two, since otherwise we could shorten it. Extend each
path at both ends to $S\sm F$. From an end in $I$ go directly to
$S\sm F$. From an end representing $U\in\calU$ go first to an
unused vertex of $K_U=U$, then to $S\sm F$. Each of the $a-2p$
remaining representatives is off the paths. For a singleton take
a path of length two through its vertex. For any other unpaired
member of type I take an edge between two unused vertices of its
clique and extend it at both ends to $S\sm F$.

The ends in $S\sm F$ can be chosen distinct. Indeed, when choosing
a vertex in a type I clique we exclude the at most $2p$ vertices
on the original paths and at most two further vertices. The remaining
vertices of the clique have at least
$k-\lambda-2p-2$ neighbours in $S$ by~\eqref{boundary}. Each vertex
of $I$ has more than $0.62k$ neighbours there. Since $2p\le a<16z$,
\[
 |F|+2m\le k/3+19.32z<\min\{0.62k,k-\lambda-2p-2\}.
\]
This suffices, as the number of paths is $a-p\le m-g$ by
\paperref{Lemma}{bound}. Reserve one of the edges used in each type I
clique $K_U$.

Mark the path ends, the vertices of $I$ and the ends of all reserved
edges. A closed section between consecutive marks is an
\emph{interval}. Call it \emph{ordinary} unless it is a reserved edge.
Every vertex on the paths is in some ordinary interval, since
reserved edges are internal and pairwise disjoint. If $d$ edges have
been reserved and $|\calP|\le m$, the number of ordinary intervals is
\begin{equation}\label{ordinary}
 |\calP|+|I|+2d-d\le m+a+g\le25.66z.
\end{equation}
Within an ordinary interval we may replace a section without losing
any mark or reserved edge, provided the new section has the same ends
and is otherwise disjoint from the paths.

Consider in turn each $U$ of type II. Shorten the ordinary intervals
whenever two nonconsecutive vertices of the same clique $K_{U'}$
occur in one of them, using the edge between these vertices.
If an edge of $K_U$ occurs on a path, reserve it and mark its ends.
Otherwise every ordinary interval meets $K_U$ at most once. Let
\[
 A_U=K_U\sm V(\calP),\qquad
 B_U=(U\cap V(\calP))\cup(S\sm F).
\]
By~\eqref{ordinary}, $|A_U|>60z-25.66z>26z$.

There are $26z$ disjoint $(A_U,B_U)$-paths in $G[U\cup(S\sm F)]$.
Indeed, if a set $Z$ of fewer than $26z$ vertices met all these
paths, then $Z\cup\bd U\cup F$ would separate $A_U\sm Z$ from
$(S\sm F)\sm Z$ in $G$. Both sets are nonempty, whereas
\[
 |Z\cup\bd U\cup F|<26z+\lambda+k/3<k.
\]
The assertion follows by Menger's theorem.

Each of the $26z$ paths ends either at an unused vertex of $S\sm F$
or on a path of $\calP$. In the latter case assign its end to an
ordinary interval containing it. Since $26z>25.66z+1$, two paths
end at unused vertices of $S\sm F$ or two ends are assigned to the
same interval. Join the two initial vertices in $A_U$ by their
edge in $K_U$. In the former case add the resulting path to $\calP$.
In the latter substitute it for the section between the two assigned
ends. In either case reserve the joining edge and mark its ends.

At most one path was added for each member of type II. Thus
$|\calP|\le a-p+g\le m$ throughout, as required in~\eqref{ordinary}.

\subsection{Inserting the vertices of \texorpdfstring{$P$}{P}}

We first insert the vertices of $P\cap T$, then those of $P\sm T$.
Accordingly put $P_0=P\cap T$ in the first part of the argument and
$P_0=P$ in the second. At each step mark the path ends, $I$, the ends
of the current reserved edges and $P_0\cap V(\calP)$.

Take $x\in P_0\sm V(\calP)$. If $x\in K_U$, replace the reserved
edge $uv$ of $K_U$ by $uxv$ and reserve $ux$. We may assume, then,
that $x\notin I\cup K$. Take the fan in~\eqref{fan} and stop each
arm when it first reaches $V(\calP)\cup K$. The resulting $\lambda$
ends are distinct. Orient the paths of $\calP$ and assign each fan
end to an ordinary interval as follows.
\begin{enumerate}
\item An end on a path is assigned to any ordinary interval containing it.
\item An end off the paths lies in a unique $K_U$. If $uv$ is its
reserved edge in the direction of the path, assign the end to the
interval immediately preceding $uv$.
\end{enumerate}
The interval in (ii) is ordinary and determines $uv$ uniquely.
Each path contains a vertex of $I$ or a reserved edge, a property
preserved by the changes below. Its first and last intervals are
therefore distinct and ordinary. Call them \emph{end intervals}
and the other ordinary intervals \emph{internal intervals}.

\proofpart{Claim} \emph{Two fan ends are assigned either to one interval
or to end intervals of distinct paths.}

Suppose not. Each interval receives at most one end, and all end
intervals together receive at most two. Put $d=|\calU|$. Count
internal intervals by their initial vertices. Of the two ends of
a reserved edge only the second can start an ordinary interval.
In the first part of the argument this gives
\[
 22z=\lambda\le2+|I|+d+|P\cap T|<2+16z+3.45z<22z,
\]
a contradiction.

In the second part $x\notin T$. Let $C=\Cp(x;D-T)$ and
$T_0=T\cap V(\calP)$. Since $|T|<2j$, each $G[K_U\sm T]$ is
connected by \paperref{Lemma}{linked}. In particular, adding the clique
edges does not change the components of $D-T$.

Omit the at most $|T\sm T_0|$ arms meeting $T\sm T_0$. Every
remaining arm ends in $C\cup T_0$, since it stops at the first
vertex on a path. If its end is off the paths, the corresponding
$K_U\sm T$ lies in $C$, so both ends of the reserved edge belong
to $C\cup T_0$. Thus every interval receiving a remaining end meets
$C\cup T_0$.

Let $d_2$ count the reserved edges with both ends in $T_0$.
An internal interval meeting $C$ but missing $T_0$ lies in $C$.
Counting initial vertices gives at most $|I\cap C|+|P\cap C|+d-d_2$
such intervals. The number of ordinary intervals meeting $T_0$
is at most
\[
 |T_0|+|I\cap T_0|+|P\cap T_0|+d_2.
\]
Indeed, count one interval for each vertex of $T_0$ and one more
for each marked vertex there. Subtract one for every reserved edge
meeting $T_0$. Its ends then account for at most one extra interval,
and only if both ends lie in $T_0$. Including the omitted arms and
the two possible end intervals, we obtain
\begin{align*}
 \lambda&\le |I|+d+|P\cap C|+|P\cap T|+|T|+2\\
 &\le 16z+5.33z+3<22z
\end{align*}
by~\eqref{countB} and~\eqref{distribution}. This proves the claim.

Let $Q_x$ be the union of the two arms given by the claim. It is a
path through $x$ with interior disjoint from $V(\calP)\cup K$.
Suppose first that the two ends were assigned to the same interval.
If both lie on it, replace the intervening section by $Q_x$.
If neither lies on it, both belong to the clique whose reserved
edge $uv$ follows the interval. Writing $y,y'$ for the ends of $Q_x$,
replace $uv$ by $uy$, $Q_x$ and $y'v$ in succession, and reserve $uy$.

In the remaining case let $w$ be the end on the interval and $y$
the end off the paths. Again let $uv$ be the reserved edge following
the interval. If $w\ne u$, replace the section from $w$ to $u$ by
$Q_x$ followed by $yu$, retaining $uv$. If $w=u$, replace $uv$ by
$Q_x$ followed by $yv$ and reserve $yv$.

Finally suppose the assigned intervals are end intervals of different
paths. At an end on a path keep the section from that vertex to the
opposite end of the path. For an end $y$ off the paths, the interval
preceding the corresponding edge $uv$ must be the first interval.
Keep the section from $u$ to the last vertex of the path and prefix
$yu$. Join the two sections by $Q_x$. The resulting path contains
all the internal marks and reserved edges of both paths.

In each case we have covered $x$ without increasing $|\calP|$ or
losing any vertex of $I$ or any covered vertex of $P_0$. Each clique
still has a reserved edge. Repetition gives a family covering $P$.

\subsection{Replacing the clique edges}

We now dispense with the marks on $I\sm P$ and the reserved edges.
Among all families of disjoint paths in $H^+$ covering $P$, with
ends in $S\sm F$ and interiors in $D$, take $\calP$ with the fewest
paths and then with minimum total length. Thus $|\calP|\le m$
and each path meets $P$. Mark only the path ends and the vertices
of $P$. As before, an interval is the closed section between successive
marks. By minimality of length each interval meets a given $K_U$ in
at most two vertices, consecutive if there are two.

\Needspace{5\baselineskip}
\begin{lemma}\label{intervals}
At most $j$ intervals meet any one $K_U$.
\end{lemma}
\begin{proof}
Let $C$ be the component of $D-T$ containing $K_U\sm T$. It is also
a component of $H-T$. Among the intervals with both ends in $P$,
at most $|T|+|P\cap T|$ meet $T$, since only vertices of $P\cap T$
can occur twice. Those meeting $K_U$ but missing $T$ lie in $C$.
Orienting the paths and counting initial vertices bounds their
number by $|P\cap C|$.

If end intervals on two different paths met $K_U$, choose a vertex
of $K_U$ in each. Join the chosen vertices by their clique edge,
keeping on either path the section to the opposite end. This saves
one path and still covers $P$, a contradiction. Hence at most two
end intervals meet $K_U$. By~\eqref{distribution} the total is at
most $5.33z+3<6z=j$.
\end{proof}

\begin{proof}[{Completion of the proof of \paperref{Lemma}{local}}]
Fix $U\in\calU$ and put $W=K_U\cap V(\calP)$. Let $r$ count the
edges of $\calP$ with both ends in $K_U$ and let $s$ count the
vertices of $W$ incident with none of these edges. The $r$ edges
occur in distinct intervals. Each of the $s$ vertices lies in an
interval meeting $K_U$ only there. Thus $r+s\le j$ by
\paperref{Lemma}{intervals}.

We replace the $r$ edges by paths in $G[K_U]$. To make their
terminal pairs disjoint, whenever two of the edges share a vertex
$v$, keep $v$ as terminal for one edge and use a neighbour of $v$
outside $W$ for the other. All other ends remain unchanged.
Choose the new neighbours successively, avoiding $W$ and earlier
choices. This is possible since $\delta(G[K_U])\ge2j$ and the final
set, including the $s$ vertices incident with none of the edges,
has size $2r+s\le2j$.

Enlarge this set to $2j$ vertices and pair the $2j-2r$ vertices
outside the specified pairs arbitrarily. By \paperref{Lemma}{linked}
there are $j$ disjoint paths joining the pairs in $G[K_U]$.
Discard those for the extra pairs. Every vertex of $W$ was a
terminal, so none is internal to a retained path. Restore the edges
from the new terminals to their respective vertices $v$. Two
replacement paths now meet only where the original edges had a
common end. Since the $K_U$ are disjoint, the replacements for
different $U$ do not interfere. We have obtained the required paths
in $G$.
\end{proof}

\section{Proof of Theorem~\ref{main}}\label{finish}

Suppose the theorem is false. Let $A^*$ be a minimal noncyclable
set in $G$ with $|A^*|=k+z\le k+\lfloor k/100\rfloor$.
By \paperref{Theorem}{HM}, $z>\sqrt{k}/3$. Hence $9z^2>k\ge100z$ and
$z\ge12$. Take a cut $S$ as in \paperref{Proposition}{cut}. Put
\[
 \sigma=|S|-k,\qquad \rho=k-\omega_{A^*}(G-S).
\]
Then $0\le\sigma\le3.45z$ and $\sigma+\rho\le4.33z$.

\Needspace{8\baselineskip}
Let $\LL$ be the family of components of $G-S$ containing just one
vertex of $A^*$ and let $N=|\LL|$. Since
\[
 |A^*\cap S|+\sum_{\substack{C\in\K(G-S)\\C\cap A^*\ne\varnothing}}
 (|C\cap A^*|-1)=z+\rho,
\]
at most $z+\rho$ components contain two or more vertices of $A^*$.
Consequently
\begin{equation}\label{single}
 N\ge k-z-2\rho\ge k-9.66z,\qquad |A^*\cap S|\le5.33z.
\end{equation}

For each $C\in\LL$ let $A^*\cap C=\{a_C\}$ and fix an $(a_C,S)$-fan
$\mathcal F_C$ of order $k$ with set of ends $B_C$. Any two vertices
of $B_C$ can be joined through $a_C$ using only $C$ internally. Put
\[
 S_0=\{x\in S:|\{C\in\LL:x\in B_C\}|\ge2N/3\},\qquad L=S\sm S_0.
\]
Each fan misses $\sigma$ vertices of $S$, and each vertex of $L$ is
missed by more than $N/3$ fans. Hence
\begin{equation}\label{few}
 |L|\le3\sigma\le10.35z.
\end{equation}

For $W\subseteq L$ put $\Gamma(W)=\{C\in\LL:e(C,W)>0\}$.
Here adjacency in $G$ matters, whether or not the edge belongs to
a chosen fan. Choose $U\subseteq L$ maximising $2|U|-|\Gamma(U)|$.
Comparing $U$ with $\varnothing$ and with $U\cup W$, respectively,
gives
\[
 |\Gamma(U)|\le2|U|,\quad
 |\Gamma(W)\sm\Gamma(U)|\ge2|W|\qquad(W\subseteq L\sm U).
\]
Write $\LL'=\LL\sm\Gamma(U)$. By Hall's theorem, with each vertex
of $L\sm U$ taken twice, we can assign to each such vertex two
members of $\LL'$ adjacent to it, all assignments distinct.

Set $S'=S\sm U$, $u=|U|$ and $b'=|\LL'|$. Since $N>2|L|+1$,
at least two members of $\LL'$ remain. Each is a component of
$G-S'$ and has all $k$ fan ends in $S'$. Thus $S'$ is a cut and
$u\le\sigma$.

Let $\calD=\K(G-S')\sm\LL'$. For $D\in\calD$ put
$P_D=A^*\cap D$ and $m_D=\lfloor e(D,S')/k\rfloor$.
Each $C\in\LL'$ contributes at least one to the sum
in~\eqref{budget} for $S'$. Since $b'\ge k-z-2\rho-2u$,
\begin{align}
 \sum_{D\in\calD}m_D
 &\le |S'|-b'\le z+2(\sigma+\rho)+u-\sigma\le9.66z,
 \label{remm}\\
 \sum_{D\in\calD}|P_D|
 &\le k+z-b'\le2z+2(\sigma+\rho)+2(u-\sigma)\le10.66z.
 \label{remp}
\end{align}

Fix $D\in\calD$ with $P_D\ne\varnothing$ and put $T=D\cap U$.
Then $|T|\le3.45z$. Each component $C$ of $D-T$ is a component of
$G-S$. At least $\omega_{A^*}(G-S)-1$ vertices of $A^*$ lie in
other components of $G-S$, hence outside $C\cup T$. It follows that
\[
 |P_D\cap C|+|P_D\cap T|+|T|
 \le z+\rho+1+u\le5.33z+1.
\]
This gives~\eqref{distribution}, while~\eqref{scale} follows from
\eqref{remm} and~\eqref{remp}. Apply \paperref{Lemma}{local} to these
components in succession, taking for $F$ the union of $L\sm U$ and
the set of ends already used. At each application
\[
 |F|\le |L|+2\sum_{D\in\calD}m_D\le(10.35+19.32)z<k/3.
\]
We obtain $f\le\sum_{D\in\calD}m_D$ disjoint paths with ends in
$S_0$ covering $\bigcup_{D\in\calD}P_D$.

For each $v\in L\sm U$ let $C$ be one of the two components assigned to
$v$. In $G[C\cup\{v\}]$ take a path from $v$ to $a_C$. At its first
vertex on $\mathcal F_C$ follow the corresponding arm back to $a_C$,
unless that vertex is already $a_C$. Leave $a_C$ along an unused arm
ending at a free vertex of $S_0$. At most $|L|+2f+2|L|+1<k$ choices
of the last arm are excluded, allowing for ends in $L$, all previously
chosen ends and the arm just used. The two paths so obtained for
$v$ meet only at $v$ and together form a path with ends in $S_0$.

Put $\ell=|L\sm U|$. There are now $s=f+\ell$ paths and
$n=b'-2\ell$ unused members of $\LL'$. By~\eqref{single},
\eqref{few} and~\eqref{remm},
\begin{align*}
 n&\ge k-z-2\rho-2|L|\ge k-31z,\\
 n+s&=b'-\ell+f\le |S'|-\ell=|S_0|.
\end{align*}
Thus $|S_0|-2s\ge n-s$. Take $n-s$ unused vertices of $S_0$ as
trivial paths, including all uncovered vertices of $A^*\cap S_0$.
There is room for these since $n-s\ge k-52z>5.33z$.

Orient the $n$ paths and put them in any cyclic order. As in
\paperref{Section}{cut-sec}, match each gap $(x,x')$ to an unused
$C\in\LL'$ with $x,x'\in B_C$. Indeed, each such $C$ misses at
most $2\sigma\le6.9z$ gaps. Conversely, since $x,x'\in S_0$, at
least $N/3$ members of $\LL$ have both $x$ and $x'$ as fan ends.
Of these at most $|\Gamma(U)|+2\ell\le2|L|\le21z$ are unavailable.
Each gap therefore has at least
\(
 N/3-21z\ge(k-9.66z)/3-21z>6.9z
\)
choices. Hall's theorem gives the matching. Join $x$ to $x'$ by
the two arms of $\mathcal F_C$ through $a_C$. Distinct gaps use
distinct components, and the paths so joined form a circuit
containing $A^*$, a contradiction.\nobreak\quad$\square$

\section{Concluding remarks}\label{end-sec}

A graph $G$ is $t$-tough if $|S|\ge t\,\omega(G-S)$ for every
cut $S$ of $G$. By~\eqref{budget}, every $k$-connected $k$-regular
graph is $1$-tough. For graphs of toughness greater than one,
\paperref{Proposition}{cut} alone gives a linear improvement on
Dirac's bound.

\begin{corollary}\label{tough}
Let $\delta>0$ and $\eps=\min\{1/100,\delta/5\}$.
Let $G$ be a $k$-connected $(1+\delta)$-tough graph.
If $k\ge 12/\eps$, then $G$ is $(k+\lfloor\eps k\rfloor)$-cyclable.
\end{corollary}

\begin{proof}
Put $z=\lfloor\eps k\rfloor$. Suppose that $G$ has a noncyclable
set of at most $k+z$ vertices and choose such a set $A^*$ minimal
under inclusion. By Dirac's theorem, $|A^*|>k$.
Since $12\le z\le k/100$, \paperref{Proposition}{cut} gives a cut
$S$ with $\omega(G-S)\ge\omega_{A^*}(G-S)\ge |S|-4.33z$.
As $z\le\eps k\le\eps |S|$ and $\eps\le 1/100$, we obtain
\[
 \frac{|S|}{\omega(G-S)}
 \le \frac{1}{1-4.33\eps}
 = 1+\frac{4.33\eps}{1-4.33\eps}
 < 1+5\eps\le 1+\delta,
\]
contrary to the assumption that $G$ is $(1+\delta)$-tough.
\end{proof}

\Needspace{9\baselineskip}
Together with Meredith's construction~\cite{Meredith},
\paperref{Theorem}{main} gives $h(k)=\Theta(k)$.
H\"aggkvist and Mader~\cite[p.~146]{HM} suggested that the
coefficient of $k$ might be one or even two. This leads to
the following question.

\begin{question}\label{twok}
For $k\ge 3$, is every $k$-connected $k$-regular graph
$2k$-cyclable? Is every such graph $3k$-cyclable?
\end{question}

Equivalently, is $h(k)\ge k$, or even $h(k)\ge 2k$, for all
$k\ge 3$? Since $h(3)=6$, the constant $2$ would be best
possible in a uniform bound of the form $h(k)\ge ck$.

\section*{Declaration on the use of generative AI}

\noindent
ChatGPT helped us develop and refine the proofs. We also used it to
check our arguments and calculations and to revise the manuscript.

\section*{Acknowledgements}

\noindent
We thank Professor Hao Li, who introduced us to the
H\"aggkvist--Mader conjecture around 2020 and sparked our interest
in the problem.

\end{document}